\documentclass[12pt]{amsart}

\usepackage[left=15mm, right=15mm, top=15mm, bottom=15mm]{geometry}

\usepackage{float}
\usepackage[font=small,labelsep=period, figurename={Рис.}]{caption}

\usepackage[english]{babel}
\usepackage[T1]{fontenc}
\usepackage[utf8]{inputenc}

\theoremstyle{plain}
    \newtheorem{theorem}{Theorem}[section]
    \newtheorem{lemma}[theorem]{Lemma}

\theoremstyle{definition}

    \newtheorem{example}[theorem]{Example}

\usepackage[
    draft = false,
    unicode = true,
    colorlinks = true,
    allcolors = blue,
    hyperfootnotes = true,
    citecolor = red
]{hyperref}
\usepackage{amsfonts,amsmath,amssymb,amscd,amsthm,url}
\usepackage[inline]{enumitem}
\usepackage{graphicx,epsf,afterpage, wrapfig}
\usepackage{soul}
\usepackage{multicol}
\usepackage{array, tabularx}
\usepackage{braket}
\usepackage{epigraph}
\usepackage{rotating, floatflt}
\usepackage{xstring} 

\usepackage[
backend=biber,
style=numeric-comp,
sorting=none,
giveninits=true
]{biblatex}
\usepackage{csquotes}

\usepackage{xcolor}

\usepackage{ulem}

\usepackage{tikz}
\usetikzlibrary{positioning, calc, intersections, through, arrows, matrix, chains, math}
\usetikzlibrary{arrows.meta}
\usetikzlibrary{shadows}
\usetikzlibrary{graphs}
\usetikzlibrary{graphs.standard}
\usetikzlibrary{patterns}
\usetikzlibrary{decorations.pathreplacing,calligraphy,backgrounds}

\DeclareFieldFormat{usera}{\href{https://arxiv.org/abs/#1}{\texttt{arXiv:#1}}}

\renewbibmacro*{finentry}{\printfield{usera}\newunit\finentry}

\renewbibmacro{in:}{%
  \iffieldundef{usera}
    {\printtext{\bibstring{in}\intitlepunct}}
    {}%
}

\newcommand\norm[1]{\ensuremath{\left\lVert#1\right\rVert}}
\newcommand\abs[1]{\ensuremath{\left\lvert#1\right\rvert}}

\renewcommand{\Pr}{\mathrm{P}}

\DeclareMathOperator{\dist}{dist}

\newcommand{\Hcal}{\mathcal{H}}

\newcommand{\R}{\ensuremath{\mathbb{R}}}

\renewcommand{\geq}{\geqslant}

\renewcommand{\leq}{\leqslant}

\newcounter{mcnt}

\newcounter{wordcnt}

\begin{document}

\title{Kolmogorov--Arnold stability under random translations}

\author{Sviatoslav V. Dzhenzher}

\begin{abstract}
    We investigate the stability of Kolmogorov--Arnold representations under random translations.
    For an arbitrary Borel probability measure on the unit cube, we show that every Borel target function admits an exact representation almost everywhere by a single Borel outer function applied to a randomly translated sum of universal continuous inner functions, provided that the law of the translation is singular with respect to Lebesgue measure.
    Conversely, unless the input measure is concentrated on a finite set, singularity of the translation law is necessary.
    The proof is based on approximation in the mean by Lipschitz outer functions and the Baire category theorem.
    For atomless input distributions, we also show that the optimal probability of exact recovery equals the mass of the singular component of the translation law.
\end{abstract}

\thanks{\hspace{-4mm}
S.\,V. Dzhenzher: sdjenjer@yandex.ru. orcid: 0009-0008-3513-4312
\\
Moscow Institute of Physics and Technology 141701, Institutskii lane 9, Dolgoprudny, Russia}

\maketitle
\thispagestyle{empty}

\noindent \emph{Keywords:} Kolmogorov--Arnold representation theorem, stability, random translations, singular measures, approximation in the mean.

\vspace{3mm}
\noindent \emph{MSC 2020:} 
Primary: 26B40, 
Secondary:
28A20, 
28A35. 

\section{Introduction}

In 1836, in his investigation of Jerrard's method, Hamilton \cite{Hamilton1836} showed that the general algebraic equation of degree seven can be reduced by means of radicals to an equation of the form
\[
    z^7+az^3+bz^2+cz+1=0.
\]
Thus, the problem of finding its roots is essentially reduced to a problem of three variables.
In his thirteenth problem, Hilbert asked whether a root of such an equation could be expressed by superpositions of functions of two variables (see \cite{Morris-2021-hilbert13,Arnold-Shimura-1976-superposition}). The continuous version of this problem was resolved affirmatively in 1956--57 by Kolmogorov and Arnold in their companion papers \cite{Kolmogorov56,Arnold57,Kolmogorov57}.
Their result, now known as the Kolmogorov--Arnold representation theorem (KART), established that continuous functions of many variables can be represented by continuous functions of one variable and addition alone.

The questions concerning the regularity of the resulting inner and outer functions, as well as the constructive nature of KART, have been studied for many years. Among the classical contributions are the results of Vitushkin \cite{Vitushkin-1954,Vitushkin-overview} on limitations of smooth superpositions, the improvement of the regularity of inner functions by Fridman \cite{Fridman}, and the proof of KART by the Baire category argument due to Kahane \cite{Kahane}. For constructive approaches to the theorem, see \cite{Sprecher96,Sprecher97,Braun-Griebel-2009}.

The relevance of KART to neural networks was discussed in \cite{HechtNielsen87,Girosi-Pogio,Kurkova91} long before the advent of Kolmogorov--Arnold Networks (KANs) \cite{KAN,KAN2}. The latter have renewed interest in the mathematical properties of Kolmogorov--Arnold representations.
In particular, the continuity assumptions of the classical theorem need not always be retained.
In \cite{Ismailova-Ismailov}, Ismayilova and Ismailov showed that representations of arbitrary multivariate functions, including discontinuous and unbounded ones, become possible when the corresponding outer functions are allowed to be discontinuous or unbounded.
See also \cite{Ismailov-2026} for a discussion of the distinction between the classical theorem and its generalisations.

Another question that arises naturally in connection with neural networks is whether the expressivity provided by KART is stable under perturbations of the hidden layer (one may call these adversarial attacks).
In \cite{DzhenzherFreedman-25}, we investigated this question and established stability against prescribed countable families of homeomorphisms, under the assumption that the reparameterisation is known and the outer function may depend on it.
Related questions for discontinuous target functions were considered in \cite{Dzhenzher26-ka-disc}.
A different setting was studied in \cite{Dzhenzher26-ka-trans}, where the outer function was required to be independent of the actual translation of the hidden layer. For bounded translations, a uniform approximation result was obtained.

In this paper, we abandon the requirement of uniform approximation and consider the stability of Kolmogorov--Arnold representations in the mean. More precisely, we endow both the domain of the target function and the space of translations with probability measures.
The inner functions remain continuous and universal, whereas the outer function may depend on the target function and the law of the translation, but not on the particular realisation of the translation.
It turns out that, under these assumptions, the question of stability admits a complete answer. Remarkably, in contrast to the classical KART, no sum of several superpositions is required.
Our proof proceeds via approximation in the mean by Lipschitz outer functions and a subsequent passage to an exact representation.

The article is organised as follows.
Section~\ref{s:main} presents the theoretical background and the main result (Theorem~\ref{t:ka-repr}).
Section~\ref{s:proof} is devoted to its proof.
Section~\ref{s:conclusion} provides a probabilistic interpretation of the main result, establishes the optimal probability of exact recovery and outlines further questions.

\section{Background and main results}\label{s:main}

Denote \(I := [\,0,1\,]\).

We recall the Kolmogorov--Arnold representation theorem in its version with a common outer function, due to Lorentz \cite{Lorentz1962}; see a more modern exposition in \cite{Lorentz-Golitschek-Makovoz}.

\begin{theorem}[Kolmogorov, Arnold; 1956--57]
    Let $n>1$ be an integer. \\
    There exist universal `inner' continuous functions $\phi_{p,q}\colon I\to I$, $p=1,\ldots,n$, $q=1,\ldots,2n+1$, such that \\
    for any `target' continuous function $f\colon I^n\to\R$, \\
    there exists an `outer' continuous function \(g\colon\R\to\R\) such that
    \[
        f(x)=\sum_{q=1}^{2n+1}
        g\left(\sum_{p=1}^n\phi_{p,q}(x_p)\right)
        \quad \text{for}\quad x=(x_1,\ldots,x_n)\in I^n.
    \]
\end{theorem}

An important feature of this theorem is that the inner functions $\phi_{p,q}$ are independent of $f$.

In \cite{DzhenzherFreedman-25}, we showed that the inner functions can be chosen in such a way that the Kolmogorov--Arnold representation remains valid under certain transformations of these functions. More precisely, the following result was obtained.

\begin{theorem}[Dzhenzher, Freedman; 2025]\label{t:df}
    Let $n>1$ be an integer. Let \(\Hcal\) be an at most countable family of homeomorphisms of \(\R^{2n+1}\). \\
    There exist universal `inner' continuous tuples $\phi_p\colon I\to I^{2n+1}$, $p=1,\ldots,n$, such that \\
    for any `target' continuous function $f\colon I^n\to\R$ and any `adversarial' reparameterisations \(h_1,\ldots,h_n\in\Hcal\), \\
    there exists an `outer' continuous function \(g\colon\R\to\R\) such that
    \[
        f(x)=\sum_{q=1}^{2n+1}
        g\left(\sum_{p=1}^n h_{p,q}(\phi_p(x_p))\right)
        \quad \text{for}\quad x=(x_1,\ldots,x_n)\in I^n,
    \]
    where \(h_{p,q}\) denotes the $q$-th coordinate function of $h_p$.
\end{theorem}

The outer function $g$ in this theorem may depend on both $f$ and the choice of homeomorphisms.
A stronger stability property would require the representation to remain valid for a fixed outer function under all admissible transformations of the inner functions.

As discussed in the concluding section of \cite{DzhenzherFreedman-25}, difficulties in extending such stability results to continuous families of
homeomorphisms arise even in the case of translations.
A result in this direction was obtained in \cite{Dzhenzher26-ka-trans} for bounded translations.
It was shown that every continuous function $f\colon I^n\to\R$ can be approximated arbitrarily well by superpositions of the form
\[
    \sum_{q=1}^m
    g\left(\sum_{p=1}^n\phi_{p,q}(x_p)+t_q\right)
\]
uniformly with respect to both $x\in I^n$ and all translations $t=(t_1,\ldots,t_m)\in[\,-C,C\,]^m$, for any prescribed $C>0$.
However, the number $m$ of summands may grow as the required approximation error decreases.

In the present paper, instead of requiring uniform approximation, we consider an error averaged with respect to both the argument of the target function and the translation parameter.
Under suitable assumptions on the distribution of translations, this approach allows us to obtain an exact representation almost everywhere using only one summand.

Recall that two Borel measures \(\nu_1,\nu_2\) on $\R$ are said to be \emph{singular} if there exists a Borel partition \(X_1\sqcup X_2=\R\) such that \(\nu_1(X_2) = \nu_2(X_1) = 0\).
For example, any delta measure and the classical Lebesgue measure are singular; below, we will omit the word `classical' when speaking of the Lebesgue measure.
All measures are automatically presumed $\sigma$-additive.

\begin{theorem}\label{t:ka-repr}
    Let $n\geq 1$.
    Let \(\mu\) be a probability Borel measure on \(I^n\).
    Let \(\nu\) be a probability Borel measure on \(\R\) that is singular with respect to the Lebesgue measure. \\
    Then there exists a universal `inner' continuous tuple \(\phi=(\phi_1,\ldots,\phi_n)\colon I\to I^n\) such that \\
    for any `target' Borel function \(f \colon I^n\to\R\) \\
    there exists an `outer' Borel function $g\colon\R\to\R$ such that
    \[
        f(x) = g\left(\sum_{p=1}^n \phi_p(x_p) + t\right)
    \]
    for \(\mu\otimes\nu\)-a.e. $(x,t)\in I^n\times\R$.

    Conversely, if \(\mu\) is not concentrated on a finite subset of \(I^n\) (i.e., there is no such finite set \(E\subset I^n\) that \(\mu(E)=1\)), the existence of such a tuple \(\phi\) implies that \(\nu\) is singular with respect to the Lebesgue measure.
\end{theorem}

As we will see from the proof, the set of appropriate tuples $\phi$ is dense in \(C(I,I^n)\) with the sup-norm.

It is clear that \(\mu\) being concentrated on a finite set moves us from continuous analysis to combinatorics.
Otherwise, the result becomes precise.
Thus, when the input measure $\mu$ is not concentrated on a finite set, Theorem~\ref{t:ka-repr} provides a necessary and sufficient condition on the law of the translation. In particular, the admissible laws are not restricted to discrete distributions: they include, for example, the standard
Cantor distribution.

Before moving to the proof, we provide simple examples illustrating the non-triviality of the result.

\begin{example}
    Here we show that the outer function $g$ need not be continuous, even when $f$ is continuous.
    Let \(n>1\), \(\mu\) be a uniform distribution on $I^n$, and \(\nu=\delta_0\).
    Then Theorem~\ref{t:ka-repr} claims that there exists a universal `inner' continuous tuple \(\phi=(\phi_1,\ldots,\phi_n) \in C(I,I^n)\) such that for the coordinate functions \(f_j(x)=x_j\), there exist `outer' Borel functions $g_j\colon\R\to\R$ such that
    \[
        x_j = g_j\left(\sum_{p=1}^n \phi_p(x_p)\right)
    \]
    for \(\mu\)-a.e. $x\in I^n$.
    Thus, if all $g_j$ are continuous, we obtain the equalities for all $x\in I^n$.
    So, for the continuous tuple \(G=(g_1,\ldots,g_n)\colon\R\to I^n\), we have that
    \[
        x = G\left(\sum_{p=1}^n \phi_p(x_p)\right).
    \]
    Hence, the function
    \[
        x \mapsto \sum_{p=1}^n \phi_p(x_p)
    \]
    is a continuous embedding \(I^n\to\R\), which is impossible.
\end{example}

\begin{example}
    Here we show the non-triviality of the result even when \(n=1\).
    Let $\mu$ be the uniform distribution on $I$ and let $\nu$ be the standard Cantor distribution.
    Then even for the target function $f(x)=x$, the representation cannot be obtained by taking the inner function to be the identity.
    Indeed, by Fubini's theorem, this would imply that $g(u)=u-t$ for Lebesgue-a.e. $u\in[\,t,t+1\,]$ for $\nu$-a.e. $t$, which yields a contradiction upon considering two distinct translations whose corresponding intervals overlap on a set of positive Lebesgue measure.
\end{example}

\section{Proof of the main result}\label{s:proof}

The proof relies on measure theory results such as the Fubini--Tonelli theorem and Lebesgue decomposition.
For details see, for example, \cite{BogachevSmolyanov-real-func}.

For a Borel measure $\nu$ on $\R$ and for \(a\in \R\), define the Borel measure \(\nu_a\)
by
\[
    \nu_a(B) := \nu(B-a).
\]

\begin{lemma}[Singularity]\label{l:singular}
    Let \(\nu\) be a Borel probability measure on \(\R\) that is singular with respect to the Lebesgue measure~$\lambda$.
    Then \(\nu_a\) and \(\nu\) are singular for $\lambda$-a.e. $a\in\R$.
\end{lemma}

\begin{proof}
    Take a Borel set \(N\subset\R\) such that \(\nu(N) = 1\) and \(\lambda(N)=0\).
    By Tonelli's theorem,
    \[
        \int_\R \nu(N-a)\,d\lambda(a) =
        \int_\R \lambda(N-t)\,d\nu(t) = 0.
    \]
    Hence \(\nu_a(N) = \nu(N-a) = 0\) for $\lambda$-a.e. $a\in\R$.
\end{proof}

The proof follows the Baire category approach to the classical Kolmogorov--Arnold theorem \cite{Lorentz-Golitschek-Makovoz, Hedberg-appx};
see also \cite{DzhenzherFreedman-25} for the analogues of Lemma~\ref{l:open-dense} and Theorem~\ref{t:ka-appx} below.
However, there is an essential difference in the construction of the inner functions.
Instead of constructing $2n+1$ families of $n$-dimensional boxes ($n$-solids) of different ranks, we use only one family of pairwise disjoint $n$-solids covering almost the entire domain with respect to the input measure.
The singularity of the translation law then allows us to separate the translated distributions associated with these $n$-solids.

Fix a Borel probability measure $\mu$ on $I^n$
and a Borel probability measure \(\nu\) on \(\R\) that is singular with respect to the Lebesgue measure~$\lambda$.
For any \(f\in C(I^n, \R)\) and \(\varepsilon>0\), denote by \(U_{f,\varepsilon} \subset C(I,I^n)\) the set of tuples \(\phi\in C(I,I^n)\) such that there exists a Lipschitz function $g\colon\R\to\R$ with compact support such that
\[
    \int_\R \int_{I^n} \abs{f(x) - g\left(\sum_{p=1}^n \phi_p(x_p) + t\right)}\,d\mu(x)d\nu(t) < \varepsilon.
\]

\begin{lemma}[Open-dense]\label{l:open-dense}
    For any \(f\in C(I^n, \R)\) and \(\varepsilon>0\), the set \(U_{f,\varepsilon}\) is open and dense in \(C(I,I^n)\) with the sup-norm.
\end{lemma}

\begin{proof}[Proof of the openness in Lemma~\ref{l:open-dense}]
    Fix any \(\phi\in U_{f,\varepsilon}\).
    Let $g$ be a Lipschitz function with compact support satisfying the inequality in the definition of $U_{f,\varepsilon}$.
    Denote
    \[
        \varepsilon_0 := \varepsilon - \int_\R \int_{I^n} \abs{f(x) - g\left(\sum_{p=1}^n \phi_p(x_p) + t\right)}\,d\mu(x)d\nu(t) > 0.
    \]
    Let $L>0$ be a Lipschitz constant of $g$.
    Then for any \(\psi\in C(I,I^n)\) that is \(\frac{\varepsilon_0}{2nL}\)-close to $\phi$ we have
    \begin{multline*}
        \int_\R \int_{I^n} \abs{f(x) - g\left(\sum_{p=1}^n \psi_p(x_p) + t\right)}\,d\mu(x)d\nu(t) \leq \\ \leq
        \int_\R \int_{I^n} \abs{f(x) - g\left(\sum_{p=1}^n \phi_p(x_p) + t\right)}\,d\mu(x)d\nu(t) + \frac{\varepsilon_0}{2} < \varepsilon.
        \qedhere
    \end{multline*}
\end{proof}

\begin{proof}[Proof of the denseness in Lemma~\ref{l:open-dense}]
    Fix any \(\phi^0\in C(I,I^n)\) and \(\delta>0\).
    We need to construct \(\phi \in U_{f,\varepsilon}\) that is $\delta$-close to \(\phi^0\).
    For an integer \(m\), denote \([m] := \{1,\ldots,m\}\).

    \underline{Step~1}.
    The idea is to construct pairwise disjoint closed segments \(J_1,\ldots, J_K\subset I\) such that \(\phi^0_p\) varies sufficiently little on them, $f$ varies sufficiently little on their Cartesian products, and the union of their Cartesian products covers almost the entire $I^n$.

    Strictly speaking, let \(0<\eta < 1\) be sufficiently small to be specified later.
    Consider marginal measures
    \[
        \mu_p(B) := \mu\{x\in I^n : x_p \in B\}.
    \]
    They are probability Borel measures, hence they have an at most countable set of atoms.
    In other words, the set
    \[
        A := \bigcup_{p=1}^n \bigl\{s\in I: \mu_p\{s\} > 0\bigr\}
    \]
    is at most countable.
    Choose a sufficiently fine partition
    \[
        0 = s_0 < s_1 < \ldots < s_{K-1} < s_K  =1
    \]
    for $K\geq 2$
    such that \(s_1,\ldots,s_{K-1} \notin A\), and that \(\phi^0_p\) varies on segments $[\,s_{k-1}, s_{k}\,]$ by at most $\frac{\delta}{3}$, and $f$ varies on their Cartesian products by at most $\eta$.
    By continuity from above, for any \(p\in[n]\) and \(k\in [K-1]\),
    \[
        \lim_{h\to 0} \mu_p(s_k-h,s_k+h) = \mu_p\{s_k\} = 0.
    \]
    Hence, for sufficiently small $h$, we have
    \[
        \sum_{p=1}^n \sum_{k=1}^{K-1} \mu_p(s_k-h,s_k+h) < \eta.
    \]
    Erase intervals \((s_1-h,s_1+h),\ldots,(s_{K-1}-h, s_{K-1}+h)\) from $I$ in order to obtain segments
    \[
        J_1 := [\,0, s_1-h\,],
        \quad
        J_2 := [\,s_1+h, s_2-h\,],
        \quad\ldots\quad
        J_K := [\,s_{K-1}+h, 1\,].
    \]
    Consider $n$-solids \(S_{k_1,\ldots,k_n} := J_{k_1}\times\ldots\times J_{k_n}\).
    They are pairwise disjoint, and their union is equal to $J^n$, where
    \[
        J := \bigsqcup_{k=1}^K J_k.
    \]
    Moreover,
    \[
        I^n \setminus J^n = \bigcup_{p=1}^n \{x\in I^n : x_p \notin J\},
    \]
    hence
    \[
        \mu(I^n\setminus J^n) \leq \sum_{p=1}^n\mu_p(I\setminus J) =
        \sum_{p=1}^n \sum_{k=1}^{K-1} \mu_p(s_k-h,s_k+h) < \eta.
    \]

    \underline{Step~2}.
    Now we are ready to construct \(\phi\).
    For each \(p\in[n]\) and \(k\in[K]\), choose some point \(\varphi_{p,k}\in I\) that is \(\frac{\delta}{3}\)-close to \(\phi_p^0(J_k)\).
    Let \(\phi_p\) be constant and equal to \(\varphi_{p,k}\) on \(J_k\), and extend them linearly between these segments.
    Hence, \(\phi_p\) are piecewise linear functions $\delta$-close to $\phi_p^0$.

    Now, we impose an additional restriction on $\varphi_{p,k}$.
    To each $n$-solid \(S = S_{k_1,\ldots,k_n}\) there corresponds the sum
    \[
        \Phi(S) := \sum_{p=1}^n \varphi_{p,k_p},
    \]
    which is the value of \(\sum_{p=1}^n \phi_p(x_p)\) on $S$.
    Recall that
    \[
        \nu_a(B) = \nu(B-a)
    \]
    for $a\in \R$.
    The additional assumption on $\varphi_{p,k}$ is that for different $n$-solids \(S,S'\), the measures \(\nu_{\Phi(S)}\) and \(\nu_{\Phi(S')}\) are singular.
    By Lemma~\ref{l:singular} (Singularity), there exists \(B\subset \R\) such that its complement has zero Lebesgue measure and \(\nu_b\) is singular with $\nu$ for any \(b\in B\).
    Thus, it is sufficient to achieve that \(\Phi(S)-\Phi(S')\in B\) for distinct $S,S'$.
    Consider \(\varphi_{p,k}\) as absolutely continuous (with respect to the Lebesgue measure) independent random variables acting in the corresponding intervals $\frac{\delta}{3}$ close to \(\phi^0_p(J_k)\).
    For distinct $S$ and $S'$, the difference $\Phi(S)-\Phi(S')$ is a non-trivial linear combination of independent absolutely continuous random variables. Consequently, its distribution is absolutely continuous with respect to $\lambda$, and hence
    \[
        \Pr\{\Phi(S) - \Phi(S') \notin B\} = 0.
    \]
    Since there are only finitely many such pairs $(S,S')$, all the required conditions hold simultaneously with probability one.
    Hence, the desired realisation of $\varphi_{p,k}$ exists.
    
    \underline{Step~3}.
    It remains to construct the `outer' function~$g$.
    For each $n$-solid $S = S_{k_1,\ldots,k_n}$, choose compact sets \(K_S\subset \R\) such that they are pairwise disjoint for pairwise distinct $n$-solids, and that \(\nu_{\Phi(S)}(K_S) > 1-\eta\);
    this is possible, since measures \(\nu_{\Phi(S)}\) are regular and concentrated on pairwise disjoint Borel sets.

    For each $n$-solid $S$, choose some point \(p(S)\in S\).
    On \(K_S\), let $g$ be constant and equal to \(f(p(S))\).
    Denote
    \[
        d := \min_{S\neq S'}\dist (K_S, K_{S'}) > 0.
    \]
    Extend $g$ to $\R$ by the rule
    \[
        g(x) :=
        \begin{cases}
            f(p(S))\left(1 - \frac{3\dist(x, K_S)}{d}\right), & \text{if \(\dist(x, K_S) < \frac{d}{3}\) for some $S$}, \\
            0, &\text{outside all $\frac{d}{3}$-neighbourhoods}.
        \end{cases}
    \]
    It is clear that $g$ is Lipschitz and has a compact support.
    Moreover, \(\norm{g}_\infty \leq \norm{f}_\infty\).

    It remains to check the prescribed inequality from the definition of $U_{f,\varepsilon}$.
    For $x\in S$, we have
    \begin{multline*}
        \int_\R \abs{f(x) - g(\Phi(S) + t)}\,d\nu(t) =
        \int_\R \abs{f(x) - g(t)}\,d\nu_{\Phi(S)}(t) = \\ =
        \int_{K_S} \abs{f(x) - g(t)}\,d\nu_{\Phi(S)}(t) + \int_{\R\setminus K_S} \abs{f(x) - g(t)}\,d\nu_{\Phi(S)}(t) \leq \\ \leq
        \int_{K_S} \abs{f(x) - f(p(S))}\,d\nu_{\Phi(S)}(t) + 2\norm{f}_\infty \cdot\nu_{\Phi(S)}(\R\setminus K_S) \leq
        \eta + 2\eta\norm{f}_\infty.
    \end{multline*}
    Hence, integrating this over \(\int_{I^n}\,d\mu(x)\) and splitting the integral on \(\int_{J^n} + \int_{I^n\setminus J^n}\), we obtain
    \[
        \int_{I^n} \int_\R \abs{f(x) - g\left(\sum_{p=1}^n \phi_p(x_p) + t\right)}\,d\mu(x)d\nu(t) \leq
        \eta + 2\eta\norm{f}_\infty + 2\norm{f}_\infty \mu(I^n\setminus J^n) \leq
        \eta + 4\eta\norm{f}_\infty.
    \]
    It remains to specify \(\eta < \frac{\varepsilon}{1 + 4\norm{f}_\infty}\).
\end{proof}

\begin{theorem}[Approximation]\label{t:ka-appx}
    Let $n\geq 1$.
    Let \(\mu\) be a probability measure on \(I^n\).
    Let \(\nu\) be a probability measure on \(\R\) that is singular with respect to the Lebesgue measure. \\
    Then there exists a universal `inner' continuous tuple \(\phi=(\phi_1,\ldots,\phi_n) \in C(I,I^n)\) such that \\
    for any `target' function \(f \in L_1(I^n, \mu)\) and any \(\varepsilon>0\) \\
    there exists an `outer' Lipschitz function $g\colon\R\to\R$ with compact support such that
    \[
        \int_\R \int_{I^n} \abs{f(x) - g\left(\sum_{p=1}^n \phi_p(x_p) + t\right)}\,d\mu(x)d\nu(t) < \varepsilon.
    \]
\end{theorem}

\begin{proof}
    Since $\mu$ is a finite Borel measure on a compact metric space, $C(I^n,\R)$ is dense in $L_1(I^n,\mu)$.
    Moreover, $C(I^n,\R)$ is separable in the sup-norm.
    Let \(\{f_i\}_{i=1}^\infty\) be a family of continuous functions from \(C(I^n,\R)\) that is dense in~\(L_1(I^n,\mu)\).
    By Lemma~\ref{l:open-dense} and the Baire category theorem, the countable intersection
    \[
        \bigcap_{i,j=1}^\infty U_{f_i,2^{-j}}
    \]
    is non-empty (and, in fact, is dense).
    Choose $\phi$ from this intersection.
    Now, for any \(f\in L_1(I^n,\mu)\) and any \(\varepsilon>0\), choose \(f_i\) that is \(\frac{\varepsilon}{2}\)-close to $f$.
    Take $g$ from the definition of \(U_{f_i, 2^{-j}}\) for \(2^{-j} < \frac{\varepsilon}{2}\).
    Then
    \begin{multline*}
        \int_\R \int_{I^n} \abs{f(x) - g\left(\sum_{p=1}^n \phi_p(x_p) + t\right)}\,d\mu(x)d\nu(t) \leq \\ \leq
        \int_\R \int_{I^n} \abs{f_i(x) - g\left(\sum_{p=1}^n \phi_p(x_p) + t\right)}\,d\mu(x)d\nu(t) +
        \int_\R \int_{I^n} \abs{f(x) - f_i(x)}\,d\mu(x)d\nu(t) < \\ <
        \frac{\varepsilon}{2} + \frac{\varepsilon}{2} = \varepsilon. \qedhere
    \end{multline*}
\end{proof}

\begin{proof}[Proof of the direct part of Theorem~\ref{t:ka-repr}]
    First, let us consider \(f\in L_1(I^n, \mu)\).
    By Theorem~\ref{t:ka-appx} (Approximation), there exists a sequence \((g_i)\) of `outer' functions such that
    \[
        \int_\R \int_{I^n} \abs{f(x) - g_i\left(\sum_{p=1}^n \phi_p(x_p) + t\right)}\,d\mu(x)d\nu(t) < 2^{-i}.
    \]
    By Tonelli's theorem,
    \[
    \int_\R\int_{I^n} \sum_{i=1}^{\infty} \abs{f(x)-g_i\left(\sum_{p=1}^n\phi_p(x_p)+t\right)} \,d\mu(x)d\nu(t)
    \leq \sum_{i=1}^{\infty}2^{-i}<+\infty.
    \]
    Hence the series under the integral converges for \(\mu\otimes\nu\)-a.e. \((x,t)\). In particular,
    \[
        g_i\left(\sum_{p=1}^n\phi_p(x_p)+t\right)\xrightarrow[i\to\infty]{} f(x)
    \]
    for \(\mu\otimes\nu\)-a.e. \((x,t)\).
    Define \(g(u):=\lim_{i\to\infty}g_i(u)\) whenever the finite limit exists, and \(g(u):=0\) otherwise.
    Then \(g\) is a Borel function and provides the desired representation.

    Now apply this result to the coordinate functions \(f_j(x) = x_j\) in order to obtain `outer' functions $g_j$ such that
    \[
        x_j = g_j\left(\sum_{p=1}^n \phi_p(x_p) + t\right)
    \]
    for \(\mu\otimes\nu\)-a.e. $(x,t)\in I^n\times\R$.
    Replacing $g_j$ by $\min\{1,\max\{0,g_j\}\}$ if necessary, we may assume that $g_j$ takes values in $I$.
    Consider the Borel `decoder' \(G = (g_1,\ldots,g_n)\colon \R\to I^n\).
    Then
    \[
        x= G\left(\sum_{p=1}^n \phi_p(x_p) + t\right)
    \]
    for \(\mu\otimes\nu\)-a.e. $(x,t)\in I^n\times\R$.

    Finally, for an arbitrary Borel function \(f\colon I^n\to\R\), it remains to put
    \[
        g := f \circ G. \qedhere
    \]
\end{proof}

For the proof of the converse part, we will need the following lemma.

\begin{lemma}[Non-singularity]\label{l:non-singular}
    Let \(\nu\) be a Borel probability measure on $\R$ that is not singular with respect to the Lebesgue measure~$\lambda$.
    Then there exists $\delta>0$ such that measures \(\nu_a\) and \(\nu_b\) are not singular for \(\abs{a-b}<\delta\).
\end{lemma}

\begin{proof}
    By the Lebesgue decomposition theorem, we have the representation
    \[
        d\nu = h\,d\lambda + d\nu^s,
    \]
    where \(h\in L_1(\R,\lambda)\) is a non-negative function, and \(\nu^s\) is singular with respect to~$\lambda$.
    Denote by
    \[
        h_a(u) := h(u-a)
    \]
    the translated functions.
    It is clear that
    \[
        d\nu_a = h_a\,d\lambda + d(\nu^s)_a.
    \]
    For \(a,b\in\R\), consider the measure \(\zeta_{a,b}\) with the density
    \[
        \frac{d\zeta_{a,b}}{d\lambda} = \min\{h_a,h_b\}.
    \]
    It is clear that \(\zeta_{a,b}\leq \min\{\nu_a,\nu_b\}\).
    So, in order to prove that $\nu_a,\nu_b$ are not singular, it is sufficient to show that \(\zeta_{a,b}(\R)>0\).

    Since \(\min\{s,r\} = \frac{s+r-\abs{s-r}}{2}\) and since \(\lambda\) is translation invariant, we have
    \[
        \zeta_{a,b}(\R) = \int_\R \min\{h_a,h_b\}\,d\lambda = \norm{h}_{L_1(\lambda)} - \frac{1}{2}\norm{h-h_{a-b}}_{L_1(\lambda)}.
    \]
    Since \(\norm{h - h_c}_{L_1(\lambda)}\xrightarrow[c\to 0]{}0\), we obtain that
    \[
        \zeta_{a,b}(\R) \xrightarrow[a-b\to 0]{} \norm{h}_{L_1(\lambda)} > 0.
    \]
    Hence \(\zeta_{a,b}(\R) > 0\) for sufficiently close $a,b$.
\end{proof}

\begin{proof}[Proof of the converse part of Theorem~\ref{t:ka-repr}]
    Suppose that \(\mu\) is not concentrated on a finite subset of $I^n$ and that such a universal tuple $\phi$ exists.
    Define the function \(\varphi\colon I^n\to [\,0,n\,]\) by
    \[
        \varphi(x) := \sum_{p=1}^n \phi_p(x_p).
    \]
    As in the last step of the proof of the direct part, obtain the `decoder' \(G = (g_1,\ldots,g_n)\colon \R\to I^n\) providing
    \[
        G\left(\varphi(x) + t\right) = x
    \]
    for \(\mu\otimes\nu\)-a.e. $(x,t)\in I^n\times\R$.
    Hence, by Fubini's theorem, there exists $E\subset I^n$, \(\mu(E)=1\), such that for $x\in E$ we have
    \[
        \nu_{\varphi(x)}(G^{-1}(x)) = \nu\{t \in \R : G(\varphi(x)+t)=x\} = 1.
    \]
    Since the sets \(G^{-1}(x)\) are pairwise disjoint for different $x\in E$, we obtain that measures \(\nu_{\varphi(x)}\) are pairwise singular for different $x\in E$.

    Suppose, towards a contradiction, that \(\nu\) is not singular with respect to the Lebesgue measure~$\lambda$.
    Take $\delta>0$ from Lemma~\ref{l:non-singular} (Non-singularity).
    By this lemma, we obtain that
    \[
        \abs{\varphi(x) - \varphi(y)} \geq \delta
    \]
    for distinct \(x,y\in E\).
    But \(\varphi(x) \in [\,0,n\,]\), so \(\varphi(E)\) is a finite set.
    Hence \(E\) is finite as well, which contradicts the fact that $\mu$ is not concentrated on a finite set.
\end{proof}

\section{Conclusions and discussion}\label{s:conclusion}

We have studied the stability of the Kolmogorov--Arnold representation under random translations of the hidden sum.
In contrast to the uniform approximation setting, averaging the error with respect to the input and the translation allows us to use just one outer function applied to one sum of universal continuous inner functions.
For singular laws of the translation, approximation in the mean by compactly supported Lipschitz outer functions yields exact representations of arbitrary Borel target functions almost everywhere. Moreover, unless the input measure is concentrated on a finite set, the singularity of the law of the translation is necessary.

The result also admits an interpretation in terms of the recovery of information. Namely, let
\[
    Y=\sum_{p=1}^n\varphi_p(X_p)+T,
\]
where $X$ and $T$ are independent random variables with laws $\mu$ and $\nu$, respectively.
The decoder $G$ constructed in the proof of Theorem~\ref{t:ka-repr} allows us to recover not only $X$ but also $T$ almost surely, since
\[
    X=G(Y),\qquad
    T=Y-\sum_{p=1}^n\varphi_p(G_p(Y)).
\]
On the other hand, if $\mu$ is not concentrated on a finite set, the proof of the converse part of Theorem~\ref{t:ka-repr} shows that, in the presence of a non-zero absolutely continuous component of $\nu$, the obstruction to such recovery persists even if the inner sum is replaced by an arbitrary bounded Borel map of the input.

Moreover, the following holds.

\begin{theorem}
    Let $n\geq 1$.
    Let \(\mu\) be a probability Borel measure on \(I^n\) vanishing on singletons.
    Let \(\nu\) be a probability Borel measure on \(\R\), and
    \[
        \nu = \alpha\nu^s + (1-\alpha)\nu^a
    \]
    be its Lebesgue decomposition with respect to the Lebesgue measure, with probability measures \(\nu^s\) (singular) and \(\nu^a\) (absolutely continuous), and \(\alpha\in[\,0,1\,]\).
    Let $X$ be a random vector with the distribution $\mu$, and $T$ be an independent random variable with the distribution~$\nu$.
    Then
    \[
        \max_{\varphi,G} \Pr\left\{X=G(\varphi(X)+T)\right\} = \alpha,
    \]
    where the maximum is taken over all Borel functions \(\varphi\colon I^n\to\R\) and \(G\colon\R\to I^n\).
    Moreover, the maximum is attained for a function of the form
    \[
        \varphi(x) = \sum_{p=1}^n \phi_p(x_p),
    \]
    where the continuous functions \(\phi_p\) are provided by Theorem~\ref{t:ka-repr} applied to \(\mu\) and \(\nu^s\).
\end{theorem}

\begin{proof}
    The lower bound follows since for \(\varphi(x) = \sum_{p=1}^n \phi_p(x_p)\), by Theorem~\ref{t:ka-repr},
    \[
        \Pr\left\{X=G(\varphi(X)+T)\right\} \geq \alpha\mu\otimes\nu^s \{(x,t):x=G(\varphi(x)+t)\} = \alpha.
    \]
    The upper bound is proved as follows.
    Fix any Borel functions $\varphi,G$.
    Then the sets \(G^{-1}(x)\) are pairwise disjoint for distinct $x\in I^n$.
    Since the Lebesgue measure~$\lambda$ is $\sigma$-finite, there exists an at most countable set of $x\in I^n$ for which \(\lambda(G^{-1}(x))>0\).
    Hence, since $\mu$ vanishes on singletons and $\lambda$ is translation invariant,
    \[
        \lambda(G^{-1}(x) - \varphi(x)) = 0
    \]
    for $\mu$-a.e.~$x$.
    Hence
    \[
        \nu^a(G^{-1}(x) - \varphi(x)) = 0
    \]
    for $\mu$-a.e.~$x$.
    It remains to use
    \[
        \mu\otimes\nu^a \{(x,t):X=G(\varphi(x)+t)\} = \int_{I^n} \nu^a(G^{-1}(x) - \varphi(x))\,d\mu(x) = 0. \qedhere
    \]
\end{proof}

Note that the assertion of Lemma~\ref{l:open-dense} (Open-dense) and the result of Theorem~\ref{t:ka-appx} (Approximation) remain valid if the outer function $g$ is additionally required to be piecewise linear with finitely many linear pieces.
Indeed, in the proof of Lemma~\ref{l:open-dense}, each compact $K_S$ can be covered by a finite union of closed intervals contained in its $\frac{d}{3}$-neighbourhood.
One can then prescribe the outer function on these intervals, interpolate linearly between them, and extend it to zero outside a sufficiently large interval.
Furthermore, the existence of the Borel decoder implies that approximation in the mean can also be achieved in $L_p(\mu\otimes\nu)$ for every $1\leq p<+\infty$, for targets in $L_p(I^n,\mu)$ and with the same universal inner functions.
Indeed, if $\rho$ denotes the distribution of $Y$, then the function $f\circ G$ belongs to $L_p(\R,\rho)$ and can therefore be approximated in this space by compactly supported piecewise linear functions.

Several questions remain open. First, it is natural to consider other ways of measuring the approximation error.
For which laws of the translation can averaging with respect to the translation be replaced by taking the supremum over its support, while retaining the mean with respect to the input?
Conversely, can one obtain uniform approximation with respect to the input by averaging only over the translations, if several summands are allowed in the Kolmogorov--Arnold representation?

Second, a natural extension of our setting is to endow a space of homeomorphisms of the hidden layer with a Borel probability measure.
In analogy with Theorem~\ref{t:ka-repr}, one may ask which such measures admit stable Kolmogorov--Arnold representations in the mean, and whether an exact representation almost everywhere can be obtained.
In particular, it would be interesting to understand how the answer depends on whether the outer function may depend on the realised homeomorphism, as in \cite{DzhenzherFreedman-25}, or only on its law.

\section*{Acknowledgements}

The author is grateful to Vsevolod Zh. Sakbaev for suggesting the idea of considering approximation in the $L_1$-norm rather than in the sup-norm.

\printbibliography

\end{document}